\documentclass[10pt]{amsart}

\usepackage[utf8]{inputenc}
\usepackage[english]{babel}
\usepackage{amsmath,amssymb,amsthm,amsfonts}
\usepackage{graphicx}
\usepackage{float}
\usepackage{xcolor}
\graphicspath{ {images/} }

\usepackage[colorlinks=true,
            linkcolor=blue,
            urlcolor=blue,
            citecolor=blue,
            anchorcolor=blue]{hyperref}

\newcommand{\m}[1]{\mathcal{M}(#1)}
\newcommand{\abs}[1]{\lvert#1\rvert}
\def\Z{{\mathbb{Z}}}
\def\Out{{\rm Out}}
\def\SOut{{\rm SOut}}

\theoremstyle{plain}
\newtheorem{maintheorem}{Theorem}

\newtheorem{theorem}{Theorem}[section]
\newtheorem{lemma}[theorem]{Lemma}
\newtheorem{proposition}[theorem]{Proposition}
\newtheorem{corollary}[theorem]{Corollary}

\theoremstyle{remark}
\newtheorem{remark}[theorem]{Remark}

\theoremstyle{definition}

\begin{document}

\title[Minimal normal generation of handlebody groups]{Minimal Normal Generation of Handlebody Groups and Their Commutator Subgroups}

\author[T. Altun{\"o}z, B. Geven, E. G{\"u}l, M. Pamuk, and O. Y{\i}ld{\i}z]{T{\"u}l\.{i}n Altun{\"o}z, Berat Geven, Em\.{i}r G{\"u}l, Mehmetc\.{i}k Pamuk, and O\u{g}uz Y{\i}ld{\i}z}

\address{Faculty of Engineering, Ba\c{s}kent University, Ankara, Turkey}
\email{tulinaltunoz@baskent.edu.tr}

\address{Department of Mathematics, Middle East Technical University, Ankara, Turkey}
\email{geven.berat@metu.edu.tr}

\address{Department of Mathematics, Middle East Technical University, Ankara, Turkey}
\email{gul.emir@metu.edu.tr}

\address{Department of Mathematics, Middle East Technical University, Ankara, Turkey}
\email{mpamuk@metu.edu.tr}

\address{Department of Mathematics, Middle East Technical University, Ankara, Turkey}
\email{oguzyildiz16@gmail.com}


\begin{abstract}
We give a handlebody version of the well-suited curve criterion of Lanier and Margalit. Let $g\geq 3$. If a mapping class of the handlebody $V_g$ displaces a handle, its normal closure is the full handlebody group $\m{V_g}$ when its action on $H_1(V_g;\Z)$ has determinant $-1$, and the commutator subgroup when the determinant is $1$. In particular, $\m{V_g}$ is normally generated by an involution. In Wajnryb's notation, $t_1$ normally generates $\m{V_g}$, and $s_1t_1^{-1}$ normally generates its commutator subgroup under conjugation by elements of that subgroup. In genus two, three elements are necessary and sufficient to normally generate the handlebody group.
\end{abstract}

\maketitle

\section{Introduction}

The problem of finding small generating sets for handlebody groups has been studied by several authors. Suzuki~\cite{Suzuki} introduced a generating set consisting of six homeomorphisms, which were expressed in terms of Dehn twists on the boundary surface by Takahashi~\cite{Takahashi}. Later, Wajnryb~\cite{Wajnryb1998} obtained a finite presentation of the handlebody group $\m{V_g}$ and showed that for $g\geq 2$ it is generated by five elements. Further reductions in the number of generators have also been obtained for certain subgroups of handlebody groups. In particular, Omori~\cite{Omori2022} proved that the balanced superelliptic handlebody group is generated by four elements. In our previous work~\cite{altunoz2026}, we improved Wajnryb's bound by proving that $\m{V_g}$ is generated by three elements for $g\geq 2$.

In this paper we consider normal generation. A subset $S$ of a group $\Gamma$ normally generates $\Gamma$ if the smallest normal subgroup of $\Gamma$ containing $S$ is $\Gamma$ itself. We denote by $n(\Gamma)$ the smallest cardinality of a normal generating set of $\Gamma$. Since a normal generating set of $\Gamma$ maps onto a generating set of the abelianization $H_1(\Gamma)$, the number $n(\Gamma)$ is bounded below by the minimal number of generators of $H_1(\Gamma)$. For normal generating sets of the handlebody Torelli group and of handlebody subgroups of level mapping class groups, see Omori~\cite{OmoriTorelli}.

The mapping class group $\m{\Sigma_g}$ of a closed orientable surface is normally generated by a single Dehn twist about a nonseparating simple closed curve, since it is generated by such twists and any two of them are conjugate~\cite{primer}. The analogous statement fails for handlebody groups: for $g\geq 3$, every Dehn twist about a meridian lies in the commutator subgroup of $\m{V_g}$ (Lemma~\ref{lem:delta}), which is a proper subgroup. Nevertheless, a single element suffices.

\begin{maintheorem}\label{thm:A}
Let $g\geq 2$. Then,
\[
n(\m{V_g})=
\begin{cases}
1 & \text{if } g\geq 3,\\
3 & \text{if } g=2.
\end{cases}
\]
More precisely, for $g\geq 3$ the group $\m{V_g}$ is the normal closure of the element $t_1$ defined in Section~\ref{subsec:wajnryb}.
\end{maintheorem}

For $g\geq 3$ the abelianization of $\m{V_g}$ is cyclic of order two by a theorem of Wajnryb~\cite{Wajnryb1998}, so the commutator subgroup has index two. For this subgroup we prove the following.

\begin{maintheorem}\label{thm:B}
Let $g\geq 3$ and put $K=[\m{V_g},\m{V_g}]$. The normal closure of $s_1\overline{t_1}$ is $K$ both in $\m{V_g}$ and in $K$ itself. In particular, $n(K)=1$.
\end{maintheorem}

For mapping class groups of surfaces, the interesting question is not only whether a normal generator exists but also which elements are normal generators. Lanier and Margalit~\cite{LanierMargalit} showed that normal generators of $\m{\Sigma_g}$ are abundant. Their main tool, the well-suited curve criterion, guarantees that the normal closure of a mapping class $f$ contains the commutator subgroup as soon as some curve and its image under $f$ are in a suitable position. We prove a criterion of this kind for handlebody groups, in which the role of the curve is played by a handle. Think of $V_g$ as a ball with $g$ solid handles attached. More formally, a \emph{handle} of $V_g$ is a solid torus $W\subset V_g$ obtained as follows: a properly embedded disk $D$ separates $V_g$ into two pieces, and $W$ is the closure of a piece which is a solid torus. We say that $D$ \emph{cuts off} $W$. Thus $W$ is attached to the rest of $V_g$ along the single disk $D$, and $W\cap\Sigma_g$ is a torus with one boundary component. We say that $f\in\m{V_g}$ \emph{displaces} $W$ if $f$ is represented by a homeomorphism $f'$ with $f'(W)\cap W=\emptyset$. Let $\delta(f)\in\{\pm1\}$ denote the determinant of the automorphism of $H_1(V_g;\Z)$ induced by $f$.

\begin{maintheorem}\label{thm:C}
Let $g\geq 3$, and suppose that $f\in\m{V_g}$ displaces a handle of $V_g$. Then, the normal closure of $f$ in $\m{V_g}$ is $\m{V_g}$ if $\delta(f)=-1$, and it is $[\m{V_g},\m{V_g}]$ if $\delta(f)=1$.
\end{maintheorem}

Some hypothesis of this sort is needed. For odd $g$ the hyperelliptic involution satisfies $\delta=-1$, but its normal closure is much smaller than $\m{V_g}$ (Remark~\ref{rem:hyp}). Theorem~\ref{thm:C} applies in particular to elements of finite order, and we obtain the following.

\begin{maintheorem}\label{thm:D}
For $g\geq 3$, $\m{V_g}$ is normally generated by an involution. If $g$ is even, then $\m{V_g}$ is also normally generated by an element of order $g$.
\end{maintheorem}

In genus two, Theorem~\ref{thm:wajhom} gives a surjection $\m{V_2}\to\Z$. Every finite-order element maps to zero, so even the set of all finite-order elements has proper normal closure in $\m{V_2}$. For $g\geq 3$ with $g\equiv 1,2\pmod 4$, the involution in Theorem~\ref{thm:D} can be taken to be the rotation $z$ that appears in Wajnryb's presentation (Corollary~\ref{cor:z}).

The proof of Theorem~\ref{thm:C} has two parts. Using an argument in the spirit of Lanier and Margalit, we first show that the normal closure of $f$ contains the twist group, that is, the kernel of the natural map from $\m{V_g}$ to $\Out(\pi_1(V_g))$. This reduces the problem to the outer automorphism group of a free group, where we use a description of the normal closure of a product of two inversions in $\mathrm{Aut}(F_n)$ (Lemma~\ref{lem:inversions}). This description follows from work of Bridson and Vogtmann and also occurs in Shen's study of involutions. We include a direct proof using Magnus' generators for $IA_n$ and the level-two congruence subgroup of $\mathrm{SL}_n(\Z)$.

Our arguments use Wajnryb's presentation of $\m{V_g}$ together with his computation of its abelianization. The value of the abelianization stated in~\cite{Wajnryb1998} is not correct for $g=2$; the correct group was obtained by Ishida and Sato~\cite{IshidaSato}, who also corrected a few relations of the presentation. We use the corrected versions throughout. The main additional tool is the determinant of the action of $\m{V_g}$ on the subgroup of $H_1(\partial V_g;\Z)$ spanned by the meridians, which detects the abelianization when $g\geq 3$.

The paper is organized as follows. In Section~\ref{sec:prelim} we fix notation, recall Wajnryb's elements and the relations we need, and describe the abelianization of $\m{V_g}$. Theorem~\ref{thm:A} is proved in Section~\ref{sec:normal}, Theorem~\ref{thm:B} in Section~\ref{sec:comm}, and Theorems~\ref{thm:C} and~\ref{thm:D} in Section~\ref{sec:displace}.

\section{Preliminaries}\label{sec:prelim}

\subsection{Conventions}
Let $\Sigma_g$ be a closed, connected, oriented surface of genus $g$. We write $\m{M}$ for the group of isotopy classes of orientation-preserving self-homeomorphisms of an oriented surface or handlebody $M$. We use capital Latin letters for right-handed Dehn twists about the corresponding simple closed curves. In particular, $A_i$, $B_i$, $E_i$ and $C_I$ denote the Dehn twists about $\alpha_i$, $\beta_i$, $\epsilon_i$ and $\gamma_I$, respectively.

We write $\overline{f}$ for the inverse of a mapping class $f$, and compositions are performed from right to left. For $f,h\in\m{\Sigma_g}$ we set
\[
f^h=hf\overline{h}.
\]
Conjugation of Dehn twists then satisfies $(T_\delta)^h=T_{h(\delta)}$ for every simple closed curve $\delta$ and every $h\in\m{\Sigma_g}$ \cite[Fact~3.7]{primer}. Dehn twists about disjoint simple closed curves commute.

\subsection{Handlebody groups}
Let $V_g$ be an oriented handlebody of genus $g$ with oriented boundary $\Sigma_g$. Restriction of homeomorphisms of $V_g$ to the boundary induces an injective homomorphism $\m{V_g}\to\m{\Sigma_g}$ (see \cite{HandlebodyPrimer}), and we identify $\m{V_g}$ with the subgroup of $\m{\Sigma_g}$ consisting of mapping classes that extend to $V_g$. A simple closed curve on $\Sigma_g$ is called a \emph{meridian} if it is essential and bounds a properly embedded disk in $V_g$. A \emph{cut-system} is a family of $g$ pairwise disjoint meridians such that cutting $\Sigma_g$ along them yields a connected surface. By Griffiths~\cite{Griffiths1964Automorphisms,griffithssomeele}, a mapping class belongs to $\m{V_g}$ precisely when it preserves the set of meridians, and it suffices to check that the curves of a single cut-system are sent to meridians; see also \cite{HandlebodyPrimer}. In particular, every Dehn twist about a meridian lies in $\m{V_g}$.

\subsection{Wajnryb's models and elements}\label{subsec:wajnryb}
\begin{figure}[H]
\centering
\includegraphics[width=0.7\textwidth]{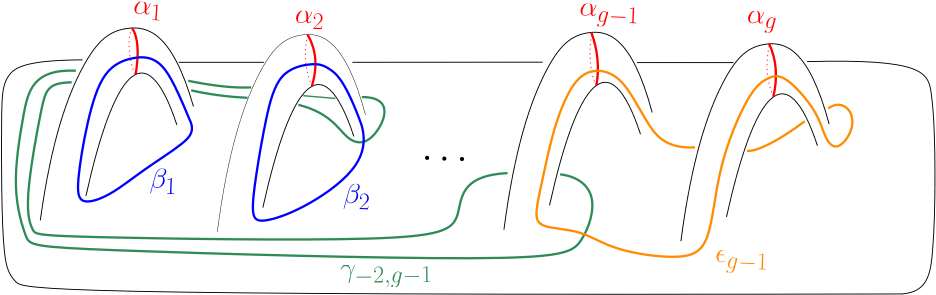}
\caption{The handlebody $V_g$ with the curves $\alpha_i$, $\beta_i$, $\gamma_{i,j}$ and $\epsilon_i$.}
\label{fig:wajmod}
\end{figure}

\begin{figure}[H]
\centering
\includegraphics[width=0.7\textwidth]{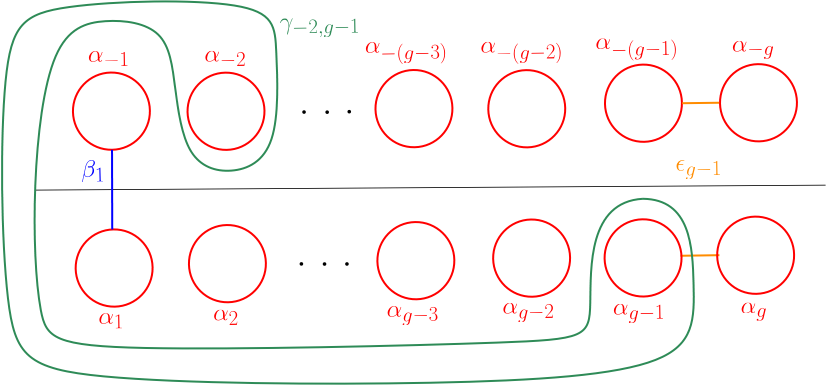}
\caption{The second model of $V_g$ with the curves $\alpha_i$, $\beta_1$, $\gamma_{-2,g-1}$ and $\epsilon_{g-1}$.}
\label{fig:2ndmodel}
\end{figure}

We recall the two descriptions of $V_g$ used by Wajnryb~\cite{Wajnryb1998}. The first model is shown in Figure~\ref{fig:wajmod} together with the curves $\alpha_i$, $\beta_i$ and $\epsilon_i$. The meridians $\alpha_1,\ldots,\alpha_g$ form a cut-system. Cutting $V_g$ along the disks bounded by them gives a $3$-ball with $2g$ spots on its boundary, indexed by $\alpha_{\pm1},\ldots,\alpha_{\pm g}$, and $V_g$ is recovered by identifying the spots $\alpha_i$ and $\alpha_{-i}$ for each $i$. This gives the second model, shown in Figure~\ref{fig:2ndmodel}. Since $\alpha_i$ and $\alpha_{-i}$ correspond to the same meridian of $V_g$, we have $A_{-i}=A_i$.

\begin{figure}[H]
\centering
\includegraphics[width=0.6\textwidth]{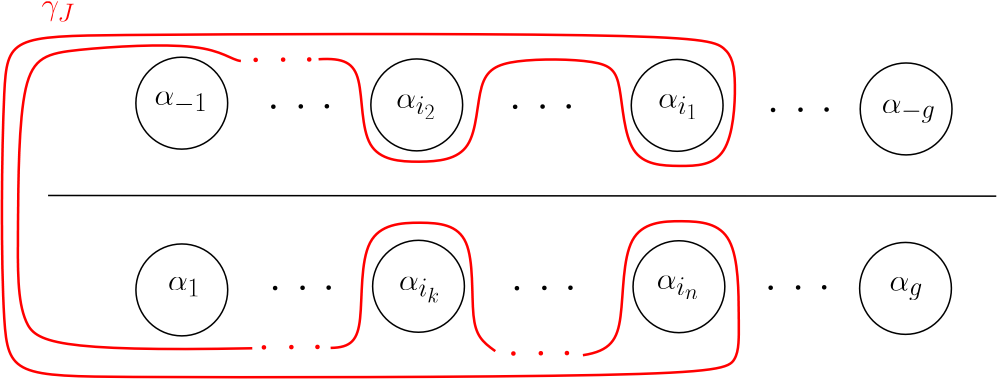}
\caption{The standard curve $\gamma_J$ for $J=\{i_1,\ldots,i_n\}\subset I_0$.}
\label{fig:gammaI}
\end{figure}

Let $I_0=\{-g,\ldots,-1,1,\ldots,g\}$. For each nonempty proper subset $I\subset I_0$, let $\gamma_I$ denote Wajnryb's standard curve $\delta_I$ in the spotted sphere \cite[Definition~2 and Figure~9]{Wajnryb1998}. It separates the spots indexed by $I$ from the remaining spots, as in Figure~\ref{fig:gammaI}. For $I=\{i,j\}$ we write $\gamma_{i,j}$. Pushing the interior of a disk bounded by $\gamma_I$ on the sphere into the ball gives a properly embedded disk in $V_g$. If a matched pair of spots lies on opposite sides of $\gamma_I$, regluing that pair connects the two sides. Otherwise each side contains a matched pair and acquires positive genus upon regluing. Thus $\gamma_I$ is a meridian, and $C_I\in\m{V_g}$.

\begin{figure}[H]
\centering
\includegraphics[width=0.45\textwidth]{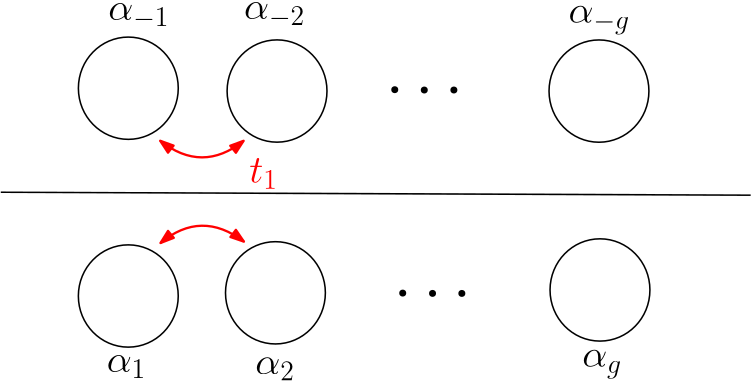}
\caption{The action of $t_1$ on the spots.}
\label{fig:t1}
\end{figure}

\begin{figure}[H]
\centering
\includegraphics[width=0.45\textwidth]{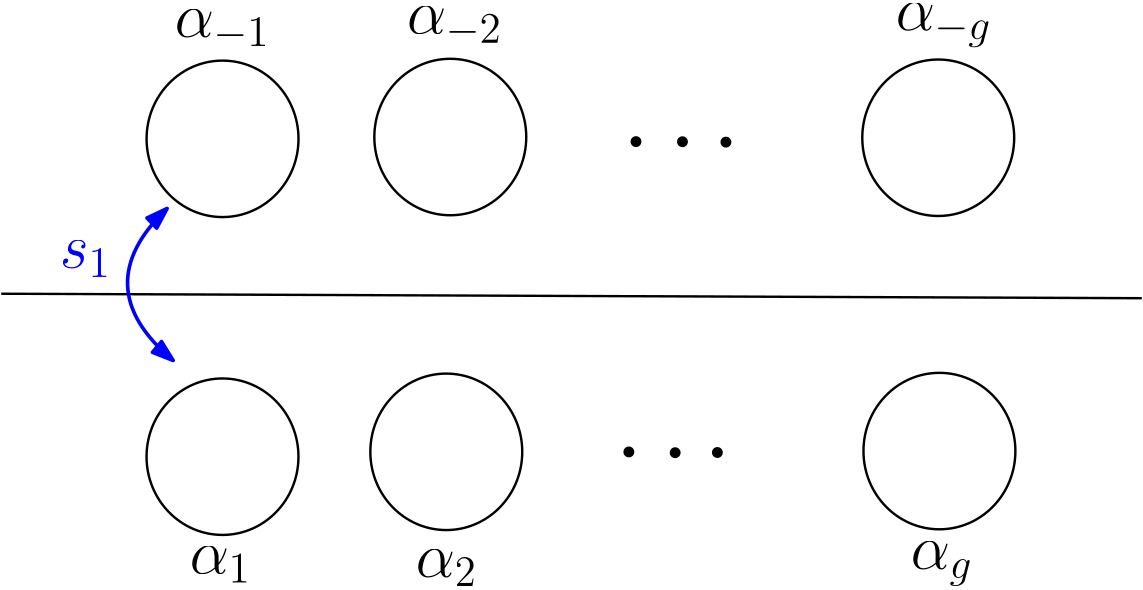}
\caption{The action of $s_1$ on the spots.}
\label{fig:s}
\end{figure}

Following Wajnryb~\cite{Wajnryb1998}, we consider the mapping classes
\[
t_i=E_iA_iA_{i+1}E_i \quad (1\leq i\leq g-1),
\qquad
s_1=B_1A_1^2B_1,
\qquad
r_{1,2}=B_2A_2C_{1,2}B_2 .
\]
Each of them extends over $V_g$. The element $t_i$ exchanges the pairs of spots $\alpha_i,\alpha_{i+1}$ and $\alpha_{-i},\alpha_{-i-1}$ and fixes the remaining spots (Figure~\ref{fig:t1}). The element $s_1$, called a \emph{knob twist}, exchanges the spots $\alpha_1$ and $\alpha_{-1}$ (Figure~\ref{fig:s}). The element $r_{1,2}$ maps $\alpha_2$ to $\gamma_{1,2}$ and fixes $\alpha_k$ for $k\neq 2$. Moreover, for $1\leq j\leq g-1$ we set
\[
k_j=A_jA_{j+1}t_j\overline{C_{j,j+1}},
\qquad
s_{j+1}=s_j^{\,k_j}.
\]
For $g\geq 3$ we shall use the identity
\begin{equation}\label{eq:C23}
C_{2,3}=C_{1,2}^{\,t_1t_2},
\end{equation}
which holds by \cite[Definition~3 and p.~211]{Wajnryb1998}; see also \cite[Section~5.1]{IshidaSato}. By \cite[p.~211]{Wajnryb1998}, we have $k_j(\alpha_j)=\alpha_{j+1}$ and $k_j(\beta_j)=\beta_{j+1}$, and consequently $s_j=B_jA_j^2B_j$ for $1\leq j\leq g$.

Our notation differs slightly from that of \cite{Wajnryb1998}. Our curve $\gamma_{i,j}$ and twist $C_{i,j}$ are the curve $\delta_{i,j}$ and the twist $d_{i,j}$ of \cite{Wajnryb1998}, and our $C_I$ is his $d_I$. In \cite{Wajnryb1998}, the symbols $\gamma_{i,j}$ and $c_{i,j}$ denote the curve $\delta_I$ and its twist for the interval $I=\{k\in I_0 : i\leq k\leq j\}$. The two conventions agree when $I=\{1,2\}$, so our $r_{1,2}$ is the element $r_{1,2}$ of \cite{Wajnryb1998}.

\begin{theorem}[{Wajnryb~\cite[Theorem~19]{Wajnryb1998}}]\label{thm:wajnryb}
For $g\geq 2$, the handlebody group $\m{V_g}$ is generated by
\[
A_1,\quad s_1,\quad r_{1,2},\quad t_1,\quad u=t_1t_2\cdots t_{g-1}.
\]
\end{theorem}

\subsection{Relations}\label{subsec:relations}
The following relations are among the defining relations of Wajnryb's presentation \cite[Theorem~18]{Wajnryb1998}, in the corrected form given in \cite[Theorem~5.1 and Remark~5.2]{IshidaSato}. In the numbering of \cite{Wajnryb1998}, relation (R1) follows from (P1) and the disjointness of the curves involved, (R2) is (P7), (R3) is (P5), (R4) is part of (P6), (R5) is part of (P8), (R6) follows from (P10)(a) and (P10)(c), and (R7) is the case $(i,j)=(1,2)$ of (P11).
\begin{itemize}
\item[(R1)] $[A_i,A_j]=1$ and $[A_i,C_I]=1$ for all $i,j$ and all $I$.
\item[(R2)] $[s_1,A_i]=1$ for all $i$; $A_i^{\,t_i}=A_{i+1}$ for $1\leq i\leq g-1$; $[A_i,t_j]=1$ for $j\notin\{i-1,i\}$; and $[t_i,s_1]=1$ for $2\leq i\leq g-1$.
\item[(R3)] $t_it_{i+1}t_i=t_{i+1}t_it_{i+1}$ for $1\leq i\leq g-2$, and $[t_i,t_j]=1$ for $\abs{i-j}\geq 2$.
\item[(R4)] $t_i^2=C_{i,i+1}\,C_{-i-1,-i}\,\overline{A_i}^{\,2}\,\overline{A_{i+1}}^{\,2}$ for $1\leq i\leq g-1$.
\item[(R5)] $[t_1,C_{1,2}]=1$.
\item[(R6)] $[r_{1,2},A_k]=1$ for $k\neq 2$, and $[r_{1,2},s_k]=1$ for $k\geq 3$.
\item[(R7)] $t_1^{\,r_{1,2}}=r_{1,2}^{\,\overline{t_1}}$.
\item[(R8)] $C_{\{1,2,3\}}A_1A_2A_3=C_{1,2}\,C_{1,3}\,C_{2,3}$ for $g\geq 3$.
\end{itemize}
Relation (R8) is the lantern relation in the four-holed sphere bounded by $\alpha_1$, $\alpha_2$, $\alpha_3$ and $\gamma_{\{1,2,3\}}$. It is the case $n=3$ of \cite[Lemma~17]{Wajnryb1998}, and it appears in \cite[Definition~3]{Wajnryb1998} as the definition of $d_I$ for $I=\{1,2,3\}$.

We record some consequences of these relations, which will be used repeatedly.

First, conjugation by $t_i$ interchanges $A_i$ and $A_{i+1}$. Indeed, $A_i^{\,t_i}=A_{i+1}$ by (R2). Moreover, $t_i^2$ is a product of twists about meridians by (R4), so it commutes with $A_i$ by (R1). Hence,
\[
A_{i+1}^{\,t_i}=t_i\bigl(t_iA_i\overline{t_i}\bigr)\overline{t_i}=t_i^2A_i\overline{t_i}^{\,2}=A_i .
\]
In particular, $t_i$ commutes with the product $A_iA_{i+1}$.

Second, for $g\geq 3$, $t_2$ commutes with $C_{2,3}$. Using the braid relation in (R3), we compute
\[
t_1^{\,t_1t_2}=t_1t_2\,t_1\,\overline{t_2}\,\overline{t_1}=t_2t_1t_2\,\overline{t_2}\,\overline{t_1}=t_2 .
\]
Conjugating the relation $[t_1,C_{1,2}]=1$ of (R5) by $t_1t_2$ and using \eqref{eq:C23}, we obtain $[t_2,C_{2,3}]=1$.

These two facts give
\begin{equation}\label{eq:kt}
[k_1,t_1]=1 \quad\text{and, if } g\geq 3,\quad [k_2,t_2]=1 .
\end{equation}
Indeed, $k_1=A_1A_2\,t_1\,\overline{C_{1,2}}$, and each of the three factors $A_1A_2$, $t_1$ and $C_{1,2}$ commutes with $t_1$: the first by the first fact, the second trivially, and the third by (R5). The proof of $[k_2,t_2]=1$ is the same, using the second fact in place of (R5).

Third, $t_1$ and $r_{1,2}$ satisfy the braid relation. Writing (R7) as $r_{1,2}t_1\overline{r_{1,2}}=\overline{t_1}\,r_{1,2}\,t_1$ and multiplying by $t_1$ on the left and by $r_{1,2}$ on the right, we obtain
\begin{equation}\label{eq:braid}
t_1\,r_{1,2}\,t_1=r_{1,2}\,t_1\,r_{1,2}.
\end{equation}
If two elements $x$ and $y$ of a group satisfy $xyx=yxy$, then $y$ is conjugate to $x$, since
\[
(xy)\,x\,\overline{(xy)}=xyx\,\overline{y}\,\overline{x}=yxy\,\overline{y}\,\overline{x}=y .
\]
Applying this to the pair $(t_1,r_{1,2})$, by \eqref{eq:braid}, and to the pairs $(t_i,t_{i+1})$, by (R3), we get
\begin{equation}\label{eq:conj}
r_{1,2}=t_1^{\,t_1r_{1,2}}
\qquad\text{and}\qquad
t_{i+1}=t_i^{\,t_it_{i+1}} \quad (1\leq i\leq g-2).
\end{equation}
Thus $r_{1,2}$ and all $t_i$ are conjugate to $t_1$. Finally, we shall use the following elementary fact: if two elements $x$ and $y$ of a group satisfy $xyx=yxy$ and $xy=yx$, then
\begin{equation}\label{eq:commbraid}
x=y,
\end{equation}
since in this case $x^2y=xyx=yxy=xy^2$, and cancelling $xy$ gives $x=y$.

\subsection{The abelianization}\label{subsec:abel}
The abelianization of $\m{V_g}$ was computed by Wajnryb~\cite[Theorem~20]{Wajnryb1998}. His answer for $g=2$ contains an error, which was corrected by Ishida and Sato~\cite[Remark~3.5]{IshidaSato}. In the proof of \cite[Theorem~20]{Wajnryb1998}, the relation $t=sa$ between the images of $t_i$, $s$ and $a_i$ is derived from the relation (P12) defining $r_{1,3}$, which is not available when $g=2$.

\begin{theorem}[{\cite{Wajnryb1998,IshidaSato}}]\label{thm:wajhom}
The abelianization of $\m{V_g}$ is isomorphic to $\Z\oplus\Z_2\oplus\Z_2$ if $g=2$ and to $\Z_2$ if $g\geq 3$.
\end{theorem}

For $g\geq 3$ we shall need an explicit homomorphism $\m{V_g}\to\{\pm1\}$ which realizes this abelianization. It comes from the action of $\m{V_g}$ on homology. Let $L$ be the kernel of the homomorphism $H_1(\Sigma_g;\Z)\to H_1(V_g;\Z)$ induced by the inclusion. It is a free abelian group of rank $g$ with basis $x_1,\ldots,x_g$, where $x_i$ is the class of $\alpha_i$. Let $i\colon\Sigma_g\hookrightarrow V_g$ be the inclusion. If $F\colon V_g\to V_g$ extends a representative of $f\in\m{V_g}$, naturality gives $i_*f_*=F_*i_*$. Applying this to $f$ and its inverse shows that $f_*(L)=L$. Since $(fh)_*=f_*h_*$ and the determinant is multiplicative, the formula
\[
\delta\colon\m{V_g}\longrightarrow\{\pm1\},\qquad \delta(f)=\det\bigl(f_*|_L\bigr),
\]
defines a homomorphism. Its values are $\pm1$, because $f_*|_L$ is an automorphism of a free abelian group of finite rank.

\begin{lemma}\label{lem:delta}
For every meridian $c$ we have $\delta(T_c)=1$. Moreover,
\[
\delta(s_1)=\delta(t_i)=\delta(r_{1,2})=-1 .
\]
In particular, if $g\geq 3$, the kernel of $\delta$ is the commutator subgroup $[\m{V_g},\m{V_g}]$, and every Dehn twist about a meridian lies in it.
\end{lemma}

\begin{proof}
Let $c$ be a meridian, oriented in either way, and write $\langle\cdot,\cdot\rangle$ for the algebraic intersection number on $H_1(\Sigma_g;\Z)$. The twist $T_c$ acts on $H_1(\Sigma_g;\Z)$ by $x\mapsto x\pm\langle x,c\rangle c$, where the sign depends only on conventions \cite[Proposition~6.3]{primer}. The class of $c$ lies in $L$, because $c$ bounds a disk in $V_g$. Any two classes in $L$ have intersection number zero, since $L$ is spanned by the classes of the pairwise disjoint curves $\alpha_1,\ldots,\alpha_g$. Hence, $\langle x,c\rangle=0$ for every $x\in L$, so $T_c$ acts on $L$ as the identity and $\delta(T_c)=1$.

The action of the other elements on $L$ is computed in \cite[Lemma~5.3]{IshidaSato}. The element $t_i$ interchanges $x_i$ and $x_{i+1}$ and fixes the other $x_l$, so its matrix is the permutation matrix of a transposition. The element $s_1$ maps $x_1$ to $-x_1$ and fixes the other $x_l$, so its matrix is diagonal with entries $-1,1,\ldots,1$. The element $r_{1,2}$ maps $x_2$ to $-x_1-x_2$ and fixes the other $x_l$, so its matrix is upper triangular with diagonal entries $1,-1,1,\ldots,1$. Each of these matrices has determinant $-1$.

In particular, $\delta$ is surjective. Now let $g\geq 3$. Since $\{\pm1\}$ is abelian, $\delta$ is trivial on commutators, so the commutator subgroup $[\m{V_g},\m{V_g}]$ is contained in $\ker\delta$. Both subgroups have index two in $\m{V_g}$: the first by Theorem~\ref{thm:wajhom}, and the second because $\delta$ is surjective. A subgroup of index two contained in another subgroup of index two is equal to it, so $\ker\delta=[\m{V_g},\m{V_g}]$. By the first part of the lemma, every Dehn twist about a meridian lies in this kernel.
\end{proof}

\section{Normal generation of \texorpdfstring{$\m{V_g}$}{Mg}}\label{sec:normal}

\begin{theorem}\label{thm:normal}
For $g\geq 3$, the handlebody group $\m{V_g}$ is the normal closure of $t_1$.
\end{theorem}

\begin{proof}
Let $N$ be the normal closure of $t_1$ in $\m{V_g}$, and let $q\colon\m{V_g}\to\m{V_g}/N$ be the quotient map. Since $N$ is normal and contains $t_1$, it contains every conjugate of $t_1$. By \eqref{eq:conj}, every $t_i$ and the element $r_{1,2}$ are conjugate to $t_1$, so $t_1,\ldots,t_{g-1}$, $u=t_1\cdots t_{g-1}$ and $r_{1,2}$ lie in $N$. Thus $q$ maps three of the five generators in Theorem~\ref{thm:wajnryb} to the identity, and $\m{V_g}/N$ is generated by $q(A_1)$ and $q(s_1)$. These two elements commute by (R2), so $\m{V_g}/N$ is abelian. Equivalently, every commutator of $\m{V_g}$ lies in $N$, that is, $[\m{V_g},\m{V_g}]\subseteq N$.

By Theorem~\ref{thm:wajhom}, the subgroup $[\m{V_g},\m{V_g}]$ has index two, so $N$ is either $[\m{V_g},\m{V_g}]$ or $\m{V_g}$. By Lemma~\ref{lem:delta}, $\delta$ is trivial on $[\m{V_g},\m{V_g}]$, while $\delta(t_1)=-1$. Since $t_1\in N$, we conclude that $N\neq[\m{V_g},\m{V_g}]$, and hence $N=\m{V_g}$.
\end{proof}

Since $r_{1,2}$ and each $t_i$ are conjugate to $t_1$, each of these elements normally generates $\m{V_g}$ as well when $g\geq 3$.

\begin{proposition}\label{prop:genus2}
The group $\m{V_2}$ is the normal closure of $\{A_1,s_1,t_1\}$, and it is not the normal closure of any subset with fewer than three elements.
\end{proposition}

\begin{proof}
For $g=2$ we have $u=t_1$, and $r_{1,2}$ is conjugate to $t_1$ by \eqref{eq:conj}. Hence, the normal closure of $\{A_1,s_1,t_1\}$ contains all the generators in Theorem~\ref{thm:wajnryb}, and so it is $\m{V_2}$.

Conversely, let $S$ be a subset whose normal closure is $\m{V_2}$, and let $p\colon\m{V_2}\to H$ be the abelianization map. Conjugate elements have the same image in the abelian group $H$, so the image under $p$ of the normal closure of $S$ is the subgroup generated by $p(S)$. Hence, $p(S)$ generates $H$. By Theorem~\ref{thm:wajhom}, $H\cong\Z\oplus\Z_2\oplus\Z_2$, and reducing modulo two gives a surjection $H\to\Z_2^{\,3}$. The images of the elements of $S$ therefore span a vector space of dimension three over $\Z_2$, which is impossible if $S$ has fewer than three elements.
\end{proof}

\begin{proof}[Proof of Theorem~\ref{thm:A}]
For $g\geq 3$ the claim follows from Theorem~\ref{thm:normal}, since $\m{V_g}$ is nontrivial. For $g=2$ it is Proposition~\ref{prop:genus2}.
\end{proof}

\section{The commutator subgroup of \texorpdfstring{$\m{V_g}$}{Mg}}\label{sec:comm}

\begin{theorem}\label{thm:comm}
For $g\geq 3$, the commutator subgroup $[\m{V_g},\m{V_g}]$ is the normal closure of $s_1\overline{t_1}$ in $\m{V_g}$.
\end{theorem}

\begin{proof}
Let $N$ be the normal closure of $s_1\overline{t_1}$ in $\m{V_g}$. For $f,h\in\m{V_g}$ we write $f\equiv h$ if $f$ and $h$ have the same image in $\m{V_g}/N$. By Lemma~\ref{lem:delta}, $\delta(s_1\overline{t_1})=\delta(s_1)\delta(t_1)^{-1}=1$, so $s_1\overline{t_1}$ lies in the normal subgroup $[\m{V_g},\m{V_g}]$, and therefore $N\subseteq[\m{V_g},\m{V_g}]$.

For the reverse inclusion we show that $\m{V_g}/N$ is abelian. By construction $s_1\equiv t_1$. Our plan is to show that the images of the five generators in Theorem~\ref{thm:wajnryb} all lie in the subgroup generated by the images of $A_1$ and $s_1$. The main tool is \eqref{eq:commbraid}: if two elements satisfy the braid relation and their images commute, then their images are equal.

We first show that $t_i\equiv t_1$ for all $i$. In $\m{V_g}$, the element $s_1$ commutes with $t_2$ by (R2). Since $t_1\equiv s_1$, the images of $t_1$ and $t_2$ commute. As $t_1$ and $t_2$ satisfy the braid relation (R3), \eqref{eq:commbraid} gives $t_1\equiv t_2$. Suppose now that $t_{i-1}\equiv t_i$ for some $2\leq i\leq g-2$. The element $t_{i-1}$ commutes with $t_{i+1}$ by (R3), so the image of $t_i$, which equals the image of $t_{i-1}$, commutes with the image of $t_{i+1}$. Again \eqref{eq:commbraid} gives $t_i\equiv t_{i+1}$. By induction, $t_i\equiv t_1$ for $1\leq i\leq g-1$. In particular, $u\equiv t_1^{\,g-1}$.

Next we show that $s_3\equiv t_1$. By definition $s_2=k_1s_1\overline{k_1}$. Since $s_1\equiv t_1$ and $k_1$ commutes with $t_1$ by \eqref{eq:kt}, we get
\[
s_2\equiv k_1t_1\overline{k_1}=t_1 .
\]
Similarly, $s_3=k_2s_2\overline{k_2}$. Since $s_2\equiv t_1\equiv t_2$ and $k_2$ commutes with $t_2$ by \eqref{eq:kt}, we get $s_3\equiv k_2t_2\overline{k_2}=t_2\equiv t_1$.

By (R6), $r_{1,2}$ commutes with $s_3$, and $s_3\equiv t_1$, so the images of $r_{1,2}$ and $t_1$ commute. These two elements satisfy the braid relation \eqref{eq:braid}, so \eqref{eq:commbraid} gives $r_{1,2}\equiv t_1$.

We have shown that the images of $r_{1,2}$, $t_1$ and $u$ are powers of the image of $s_1$. Hence, $\m{V_g}/N$ is generated by the images of $A_1$ and $s_1$, which commute by (R2). Therefore $\m{V_g}/N$ is abelian, and $[\m{V_g},\m{V_g}]\subseteq N$.
\end{proof}

The third handle allows us to take all conjugating elements in Theorem~\ref{thm:comm} inside the commutator subgroup.

\begin{corollary}\label{cor:comm}
For $g\geq 3$, the commutator subgroup $K=[\m{V_g},\m{V_g}]$ is normally generated in itself by $X=s_1\overline{t_1}$.
\end{corollary}

\begin{proof}
Write $G=\m{V_g}$. The curves $\alpha_3$ and $\beta_3$ are disjoint from $\alpha_1,\beta_1,\alpha_2$ and $\epsilon_1$ in the standard model of Section~\ref{subsec:wajnryb}. Hence the knob twist $s_3=B_3A_3^2B_3$ commutes with both $s_1=B_1A_1^2B_1$ and $t_1=E_1A_1A_2E_1$, and so it centralizes $X$. Since $s_3$ is conjugate to $s_1$, Lemma~\ref{lem:delta} gives $\delta(s_3)=-1$. Thus $G=K\sqcup Ks_3$. For $h=ks_3$ with $k\in K$, we have
\[
hX\overline{h}=ks_3X\overline{s_3}\,\overline{k}=kX\overline{k}.
\]
Every $G$-conjugate of $X$ is therefore a $K$-conjugate of $X$. By Theorem~\ref{thm:comm} these conjugates generate $K$. As $K$ contains the nontrivial meridian twist $A_1$, it follows that $n(K)=1$.
\end{proof}

\begin{proof}[Proof of Theorem~\ref{thm:B}]
This is Theorem~\ref{thm:comm} together with Corollary~\ref{cor:comm}.
\end{proof}

\section{A displacement criterion}\label{sec:displace}

In this section we prove Theorems~\ref{thm:C} and~\ref{thm:D}. Throughout, $F_g$ denotes the free group $\pi_1(V_g)$ of rank $g$, and
\[
\pi\colon\m{V_g}\longrightarrow\Out(F_g)
\]
is the homomorphism given by the action on the fundamental group. We take the action on $\pi_1$ up to inner automorphisms, since a homeomorphism need not fix the base point. This homomorphism is surjective, and by a theorem of Luft~\cite{Luft} its kernel is the twist group $\mathcal{L}_g$, generated by Dehn twists about meridians; see also \cite{HandlebodyPrimer}. Using the lantern relation, Ishida and Sato observed that $\mathcal{L}_g$ is the normal closure of $A_1$ in $\m{V_g}$ \cite[proof of Lemma~4.3]{IshidaSato}. We write $[x,y]=xy\overline{x}\,\overline{y}$, and we compose automorphisms of free groups from right to left.

We first explain the idea of the proof of Theorem~\ref{thm:C}. Let $f$ displace a handle $W$, and let $N$ be the normal closure of $f$. If $x\in\m{V_g}$ is supported in $W$, then
\[
[x,f]=x\,\bigl(f\,\overline{x}\,\overline{f}\bigr)=x\cdot\overline{x^{f}},
\]
and $x^{f}=fx\overline{f}$ is supported in $f(W)$, which is disjoint from $W$. So the commutator, which lies in $N$, is the product of an element supported in $W$ and the inverse of a copy of it supported in $f(W)$. We use two choices of $x$. Taking for $x$ a twist about a meridian of $W$, we obtain an element of the form $T_a\overline{T_b}$, and from it the whole twist group $\mathcal{L}_g$ (Step~1). This reduces the problem to $\Out(F_g)$. Taking for $x$ a homeomorphism supported in $W$ that inverts $\pi_1(W)$ gives a product of two inversions in $\pi(N)$. Also, $\pi(f)$ acts nontrivially on $H_1(F_g;\Z/2)$. Together these facts imply that $\SOut(F_g)\subseteq\pi(N)$ (Step~2). Since $\pi^{-1}(\SOut(F_g))$ is the commutator subgroup, the value of $\delta(f)$ then decides the answer.

\subsection{The determinant}
We show that $\delta$ can also be computed on $H_1(V_g;\Z)$. Let $y_j$ be the class of $\beta_j$ in $H_1(\Sigma_g;\Z)$, and let $\tilde{y}_j$ be its image in $H_1(\Sigma_g;\Z)/L\cong H_1(V_g;\Z)$. The classes $\tilde{y}_1,\ldots,\tilde{y}_g$ form a basis of $H_1(V_g;\Z)$. Since the intersection form vanishes on $L\times L$, the formula $\langle x,\tilde{y}\rangle=\langle x,y\rangle$ gives a well-defined pairing
\[
L\times H_1(V_g;\Z)\longrightarrow\Z .
\]
The curve $\alpha_i$ meets $\beta_i$ once and is disjoint from $\beta_j$ for $j\neq i$. Orienting the curves suitably, we get $\langle x_i,\tilde{y}_j\rangle=\delta_{ij}$, so the two bases are dual to each other. In other words, the pairing is perfect: it identifies $L$ with the dual group $\mathrm{Hom}(H_1(V_g;\Z),\Z)$. Every $f\in\m{V_g}$ preserves the intersection form and the subgroup $L$, hence also this pairing. If $P$ and $Q$ are the matrices of $f_*$ on $L$ and on $H_1(V_g;\Z)$ in these dual bases, invariance of the pairing says $P^{T}Q=I$, that is, $Q=(P^{T})^{-1}$. In particular $\det Q=\det P$, so $\delta(f)$ is also the determinant of the action of $f$ on $H_1(V_g;\Z)$, as in the introduction.

Since $H_1(V_g;\Z)$ is the abelianization of $F_g$ and inner automorphisms act trivially on it, this action depends only on $\pi(f)$. Hence, $\delta=\det\circ\pi$, where $\det\colon\Out(F_g)\to\{\pm1\}$ is the determinant of the induced automorphism of $H_1(F_g;\Z)$. We denote its kernel by $\SOut(F_g)$. By Lemma~\ref{lem:delta}, for $g\geq 3$ we have
\begin{equation}\label{eq:preimage}
\pi^{-1}\bigl(\SOut(F_g)\bigr)=\ker\delta=[\m{V_g},\m{V_g}].
\end{equation}

\subsection{Meridian pairs and handles}
We call an ordered pair $(a,b)$ of disjoint, non-isotopic, nonseparating meridians \emph{admissible} if $a\cup b$ does not separate $\Sigma_g$. The last condition is what allows us to extend $\{a,b\}$ to a cut-system, and this is the key to the following lemma.

\begin{lemma}\label{lem:transitive}
\begin{itemize}
\item[(i)] The group $\m{V_g}$ acts transitively on the set of nonseparating meridians and on the set of admissible pairs.
\item[(ii)] If $W$ and $W'$ are handles of $V_g$ cut off by disks $D$ and $D'$, then there is an orientation-preserving homeomorphism $h$ of $V_g$ with $h(W)=W'$ and $h(D)=D'$.
\end{itemize}
\end{lemma}

\begin{proof}
(i) Let $(a,b)$ be an admissible pair, and let $D_a$ and $D_b$ be disjoint disks in $V_g$ bounded by $a$ and $b$. Every component of $V_g$ cut along $D_a\cup D_b$ meets $\Sigma_g$ cut along $a\cup b$, so if the former were disconnected, then so would be the latter. Hence, the cut-open handlebody is connected, of genus $g-2$, and we may extend $\{a,b\}$ to a cut-system $(a,b,c_3,\ldots,c_g)$ by choosing a cut-system of the cut-open handlebody. Cutting $V_g$ along a cut-system gives a $3$-ball with $2g$ labelled spots, and any two such balls are related by an orientation-preserving homeomorphism respecting the labels and the identifications of the spots. Gluing back, we see that $\m{V_g}$ acts transitively on cut-systems, and in particular on admissible pairs. The same argument applies to a single nonseparating meridian.

(ii) Cutting $V_g$ along $D$ gives the solid torus $W$ with one spot and a handlebody of genus $g-1$ with one spot, and similarly for $D'$. Choose orientation-preserving homeomorphisms between the corresponding pieces which map spots to spots. After an isotopy near the spot, the two homeomorphisms agree on $D$, and together they define $h$.
\end{proof}

\begin{lemma}\label{lem:pair}
Let $g\geq 3$. If $(a,b)$ is an admissible pair, then the normal closure of $T_a\overline{T_b}$ in $\m{V_g}$ is the twist group $\mathcal{L}_g$.
\end{lemma}

\begin{proof}
Let $M$ be the normal closure of $T_a\overline{T_b}$. If $h\in\m{V_g}$, then $(T_a\overline{T_b})^h=T_{h(a)}\overline{T_{h(b)}}$. By Lemma~\ref{lem:transitive}, every admissible pair is of the form $(h(a),h(b))$, so $M$ contains $T_{a'}\overline{T_{b'}}$ for every admissible pair $(a',b')$.

For $1\leq i<j\leq3$, the pair of pants bounded by $\alpha_i$, $\alpha_j$ and $\gamma_{i,j}$ gives $[\gamma_{i,j}]=x_i+x_j$ in $H_1(\Sigma_g;\Z/2)$, where the $x_i$ denote the reductions of the meridian classes. Each of the disjoint pairs
\[
(\gamma_{1,2},\alpha_1),\qquad (\gamma_{1,3},\alpha_3),\qquad
(\gamma_{2,3},\alpha_2)
\]
has independent mod-two classes. Its complement is connected, since otherwise the boundary of a complementary component adjacent to another component would give a nonempty relation between the two classes. All three pairs are therefore admissible. Since the twists $A_i$ commute with each other and with all $C_I$ by (R1), relation (R8) can be rewritten as
\[
C_{\{1,2,3\}}=\bigl(C_{1,2}\overline{A_1}\bigr)\bigl(C_{1,3}\overline{A_3}\bigr)\bigl(C_{2,3}\overline{A_2}\bigr),
\]
and each factor on the right lies in $M$. Hence, $C_{\{1,2,3\}}\in M$. The curve $\gamma_{\{1,2,3\}}$ is a nonseparating meridian, since its mod-two class is $x_1+x_2+x_3\ne0$. By Lemma~\ref{lem:transitive}, $A_1$ is conjugate to $C_{\{1,2,3\}}$, so $A_1\in M$. Since $\mathcal{L}_g$ is the normal closure of $A_1$, we obtain $\mathcal{L}_g\subseteq M$. Conversely, $T_a\overline{T_b}$ belongs to the normal subgroup $\mathcal{L}_g$, so $M\subseteq\mathcal{L}_g$.
\end{proof}

Next we describe a homeomorphism supported in a handle which inverts its fundamental group. Let $S_1$ be a regular neighbourhood of $\alpha_1\cup\beta_1$ in $\Sigma_g$; it is a torus with one boundary component. Its boundary is the curve $\gamma_{-1,1}$ (see \cite[p.~211]{Wajnryb1998}), which bounds a disk $D_1$ in $V_g$. This disk cuts off a handle $W_1$ with $S_1=W_1\cap\Sigma_g$. In the same way, $\alpha_j$ and $\beta_j$ determine a subsurface $S_j$ and a handle $W_j$.

The knob twist $s_1=B_1A_1^2B_1$ is supported in $S_1$. Since $s_1$ preserves the set of meridians, it maps $\alpha_1$ to a nonseparating curve in $S_1$ bounding a disk in $V_g$, and the only such curve up to isotopy is $\alpha_1$. Choose a representative of $s_1$ supported in the interior of $S_1$ and extend it by the identity on $D_1$. The resulting homeomorphism of $\partial W_1$ preserves the meridian slope and hence extends over $W_1$. Taking the extension to be a product in a boundary collar makes it the identity near $D_1$, so it glues to the identity on the complementary handlebody. The curve $\beta_1$ meets $\alpha_1$ once, so it represents a generator of $\pi_1(W_1)\cong\Z$. By \cite[Lemma~5.3]{IshidaSato}, $s_1(y_1)=2x_1-y_1$, so the class of $\beta_1$ in $H_1(V_g;\Z)$ is mapped by $s_1$ to its negative. Therefore this homeomorphism induces the inversion of $\pi_1(W_1)$.

Now let $W$ be any handle of $V_g$, cut off by a disk $D$. Choose $h$ as in Lemma~\ref{lem:transitive}(ii) with $h(W_1)=W$ and $h(D_1)=D$, and set $s_W=hs_1\overline{h}$. Then, $s_W$ is the identity outside $W$ and near $D$, and it induces the inversion of $\pi_1(W)$.

\subsection{Products of inversions}
In this subsection we work purely with free groups. Let $n\geq 2$, and let $e_1,\ldots,e_n$ be a basis of the free group $F_n$. For $1\leq i\leq n$ let $\varepsilon_i$ be the automorphism inverting $e_i$, and for $i\neq j$ let $\rho_{ij}$ and $\lambda_{ij}$ be the automorphisms with
\[
\rho_{ij}(e_i)=e_ie_j,\qquad \lambda_{ij}(e_i)=e_je_i,
\]
all three fixing the remaining basis elements. Let $\theta\colon\mathrm{Aut}(F_n)\to\mathrm{GL}_n(\Z)$ be the action on $H_1(F_n;\Z)=\Z^n$. For example, $\theta(\rho_{ij})=\theta(\lambda_{ij})$ is the elementary matrix sending the $i$th basis vector $e_i$ to $e_i+e_j$ and fixing the others, and $\theta(\varepsilon_i)$ is diagonal with a single entry $-1$. The kernel of $\theta$ is the group $IA_n$, which by a theorem of Magnus~\cite{Magnus} is generated by the automorphisms
\[
e_i\mapsto e_je_ie_j^{-1}\qquad\text{and}\qquad e_i\mapsto e_i[e_j,e_k],
\]
where $i\ne j$ in the first family and $i,j,k$ are pairwise distinct in the second. Each automorphism fixes the remaining basis elements.

The next lemma follows from the description of quotients of $\mathrm{SAut}(F_n)$ by Bridson and Vogtmann~\cite[Proposition~3.1]{BridsonVogtmann2011}. The same normal closure occurs in Shen's calculation for involutions~\cite[Section~5, Case~1.3(b)]{Shen2025}. We give a direct proof in $\mathrm{Aut}(F_n)$.

\begin{lemma}\label{lem:inversions}
Let $n\geq 3$, and let $P$ be the normal closure of $\varepsilon_1\varepsilon_2$ in $\mathrm{Aut}(F_n)$. Then,
\[
P=\{\varphi\in\mathrm{Aut}(F_n) : \det\theta(\varphi)=1 \text{ and } \theta(\varphi)\equiv I \pmod 2\}.
\]
\end{lemma}

\begin{proof}
Denote the right-hand side by $Q$. It is the kernel of the homomorphism $\varphi\mapsto\bigl(\theta(\varphi)\bmod 2,\det\theta(\varphi)\bigr)$, hence a normal subgroup. Since $\theta(\varepsilon_1\varepsilon_2)$ is diagonal with entries $-1,-1,1,\ldots,1$, it lies in $Q$. Therefore $P\subseteq Q$.

For the reverse inclusion we first show that $P$ contains $IA_n$. Conjugating $\varepsilon_1\varepsilon_2$ by automorphisms permuting the basis, we see that $\varepsilon_i\varepsilon_j\in P$ for all $i\neq j$. We write $\varphi\equiv\psi$ if $\varphi$ and $\psi$ have the same image in $\mathrm{Aut}(F_n)/P$. Since each $\varepsilon_i$ is its own inverse, $\varepsilon_i\varepsilon_j\in P$ means $\varepsilon_i\equiv\varepsilon_j$ for all $i,j$. Let $i,j$ be distinct and choose $k\notin\{i,j\}$, which is possible since $n\geq 3$. We claim that
\[
\varepsilon_j\rho_{ij}\varepsilon_j=\rho_{ij}^{-1},\qquad
\varepsilon_i\rho_{ij}\varepsilon_i=\lambda_{ij}^{-1},\qquad
\varepsilon_k\rho_{ij}\varepsilon_k=\rho_{ij}.
\]
Each of the displayed composites fixes $e_\ell$ for $\ell\ne i$, so it suffices to compare their values on $e_i$. We have
\[
\varepsilon_j\rho_{ij}\varepsilon_j(e_i)=\varepsilon_j(e_ie_j)=e_ie_j^{-1}=\rho_{ij}^{-1}(e_i)
\]
and
\[
\varepsilon_i\rho_{ij}\varepsilon_i(e_i)=\varepsilon_i\bigl((e_ie_j)^{-1}\bigr)=\varepsilon_i\bigl(e_j^{-1}e_i^{-1}\bigr)=e_j^{-1}e_i=\lambda_{ij}^{-1}(e_i),
\]
while $\varepsilon_k$ commutes with $\rho_{ij}$ because they involve disjoint sets of basis elements. Since $\varepsilon_i\equiv\varepsilon_j\equiv\varepsilon_k$, the left-hand sides of the three identities are congruent to each other, and hence
\[
\rho_{ij}\equiv\rho_{ij}^{-1}\equiv\lambda_{ij}^{-1}.
\]
In particular, $\rho_{ij}^2\in P$. Moreover, the automorphism $\kappa_{ij}=\rho_{ij}\lambda_{ij}^{-1}$ satisfies $\kappa_{ij}\equiv\rho_{ij}\rho_{ij}^{-1}=1$, so $\kappa_{ij}\in P$. Explicitly, $\kappa_{ij}(e_i)=\rho_{ij}(e_j^{-1}e_i)=e_j^{-1}e_ie_j$, so $\kappa_{ij}^{-1}$ is the Magnus generator $e_i\mapsto e_je_ie_j^{-1}$. For the second type of Magnus generator, let $i,j,k$ be distinct. A direct computation on the basis shows that
\[
[\rho_{ij},\kappa_{jk}^{-1}]\colon e_i\mapsto e_i[e_j,e_k],
\]
and that this commutator fixes the other basis elements; here $\kappa_{jk}^{-1}$ is the automorphism $e_j\mapsto e_ke_je_k^{-1}$. Indeed, evaluating $\rho_{ij}\kappa_{jk}^{-1}\rho_{ij}^{-1}\kappa_{jk}$ on $e_i$ from right to left gives
\[
e_i\ \mapsto\ e_i\ \mapsto\ e_ie_j^{-1}\ \mapsto\ e_ie_ke_j^{-1}e_k^{-1}\ \mapsto\ e_ie_je_ke_j^{-1}e_k^{-1}=e_i[e_j,e_k],
\]
and a similar computation shows that $e_j$ and $e_k$ are fixed. Since $P$ is normal and contains $\kappa_{jk}$, this commutator lies in $P$. By Magnus' theorem, $IA_n=\ker\theta\subseteq P$.

It remains to determine $\theta(P)$. It is a normal subgroup of $\mathrm{GL}_n(\Z)$ containing $\theta(\rho_{12}^2)$, the elementary matrix with off-diagonal entry $2$. Conjugating by signed permutation matrices and taking powers, we see that $\theta(P)$ contains every elementary matrix with off-diagonal entry in $2\Z$, and hence the normal subgroup of $\mathrm{SL}_n(\Z)$ generated by these matrices. For $n\geq 3$, Bass, Milnor and Serre~\cite[Corollary~4.3(b)]{BMS}, applied to the ring $\Z$ and the ideal $2\Z$, identify this normal subgroup with the kernel of the reduction map $\mathrm{SL}_n(\Z)\to\mathrm{SL}_n(\Z/2)$. Thus $\theta(P)$ contains every matrix of determinant one which is congruent to $I$ modulo two, which is exactly $\theta(Q)$. As $\ker\theta\subseteq P$, every $\varphi\in Q$ can be written as an element of $P$ times an element of $\ker\theta$, and so $Q\subseteq P$.
\end{proof}

\begin{lemma}\label{lem:Out}
Let $g\geq 3$, and let $K$ be a normal subgroup of $\Out(F_g)$. Suppose that $K$ contains the class of $\varepsilon_1\varepsilon_2$ for some basis of $F_g$, and that $K$ contains an element acting nontrivially on $H_1(F_g;\Z/2)$. Then, $\SOut(F_g)\subseteq K$.
\end{lemma}

\begin{proof}
Consider the homomorphism
\[
\Phi\colon\Out(F_g)\longrightarrow\mathrm{GL}_g(\Z/2)\times\{\pm1\}
\]
given by the action on $H_1(F_g;\Z/2)$ and the determinant. It is surjective. Indeed, the automorphisms $\rho_{ij}$, $\varepsilon_i$ and the permutations of the basis induce elementary matrices, sign changes and permutation matrices, which generate $\mathrm{GL}_g(\Z)$. Moreover, $\mathrm{SL}_g(\Z)$ maps onto $\mathrm{GL}_g(\Z/2)=\mathrm{SL}_g(\Z/2)$, and the class of an inversion maps to $(I,-1)$.

By Lemma~\ref{lem:inversions}, the kernel of $\Phi$ is the image of $P$ in $\Out(F_g)$; note that $P$ contains the inner automorphisms, since they lie in $IA_g$. As $K$ is normal and contains the class of $\varepsilon_1\varepsilon_2$, it contains the image of $P$, that is, $\ker\Phi\subseteq K$. It therefore suffices to show that $\Phi(K)$ contains $G\times\{1\}$, where $G=\mathrm{GL}_g(\Z/2)$, because $\Phi^{-1}(G\times\{1\})=\SOut(F_g)$.

For $g\geq 3$ the group $G$ is simple and nonabelian; see \cite{Artin}. The image $\Phi(K)$ is a normal subgroup of $G\times\{\pm1\}$. Its projection to $G$ is a normal subgroup of $G$, and it is nontrivial by our second assumption, so it is equal to $G$. If $(a,c)\in\Phi(K)$ and $b\in G$, then the commutator of $(a,c)$ and $(b,1)$ is $([a,b],1)$, because $\{\pm1\}$ is abelian, and it lies in $\Phi(K)$ because $\Phi(K)$ is normal. As $a$ runs through $G$ and $b$ through $G$, these elements generate $[G,G]\times\{1\}$, which is $G\times\{1\}$ since $G$ is simple and nonabelian. Thus $G\times\{1\}\subseteq\Phi(K)$, and $\SOut(F_g)\subseteq K$.
\end{proof}

\subsection{Proof of Theorem~\ref{thm:C}}
Let $g\geq 3$, let $W$ be a handle of $V_g$ cut off by a disk $D$, and let $f\in\m{V_g}$ displace $W$. We choose a representative, again denoted by $f$, such that $W'=f(W)$ is disjoint from $W$, and we put $E=f(D)$. Let $N$ be the normal closure of $f$ in $\m{V_g}$.

\emph{Step 1: $\mathcal{L}_g\subseteq N$.} Let $c\subset W\cap\Sigma_g$ be the boundary of a meridian disk of the solid torus $W$. Then, $f(c)$ lies in $W'$, so $c$ and $f(c)$ are disjoint, and they are not isotopic because they lie in disjoint one-holed tori and are nonseparating there. The curve $c$ does not separate the one-holed torus $W\cap\Sigma_g$, and $f(c)$ does not separate $W'\cap\Sigma_g$. Since these subsurfaces are disjoint and each is attached to the rest of $\Sigma_g$ along its boundary, $\Sigma_g$ cut along $c\cup f(c)$ is connected. Hence, $(c,f(c))$ is admissible. Using $f\overline{T_c}\,\overline{f}=\overline{T_{f(c)}}$, we obtain
\[
[T_c,f]=T_c\,f\,\overline{T_c}\,\overline{f}=T_c\,\overline{T_{f(c)}}\in N,
\]
and Lemma~\ref{lem:pair} gives $\mathcal{L}_g\subseteq N$.

\emph{Step 2: $\SOut(F_g)\subseteq\pi(N)$.} Let $U$ be the closure of $V_g\setminus(W\cup W')$. Removing $W$ from $V_g$ leaves a handlebody of genus $g-1$ which contains $W'$, and $E$ cuts $W'$ off from it. Hence, $U$ is a handlebody of genus $g-2$, meeting $W$ in $D$ and $W'$ in $E$. Fix a base point $*\in D$, put $*'=f(*)\in E$, and choose a path $\eta$ in $U$ from $*$ to $*'$. Since $V_g$ is obtained by gluing $W$, $U$ and $W'$ along the disks $D$ and $E$, van Kampen's theorem gives
\[
\pi_1(V_g,*)=\pi_1(W,*)\ast\pi_1(U,*)\ast\eta\,\pi_1(W',*')\,\overline{\eta}.
\]
Let $w$ be a generator of $\pi_1(W,*)\cong\Z$, put $w'=\eta\,f_*(w)\,\overline{\eta}$, and let $v_3,\ldots,v_g$ be a basis of $\pi_1(U,*)$. Then, $w,w',v_3,\ldots,v_g$ is a basis of $\pi_1(V_g,*)$.

Let $s_W$ be the homeomorphism constructed above, and put $s'=fs_W\overline{f}$. Then, $s_W$ is the identity on $U\cup W'$ and inverts $w$, while $s'$ is the identity on $W\cup U$ and inverts $w'$. In particular, both fix $*$ and the path $\eta$, and with respect to the basis above they induce the inversions $\varepsilon_w$ and $\varepsilon_{w'}$. Since
\[
[s_W,f]=s_W\,f\,\overline{s_W}\,\overline{f}=s_W\,\overline{s'}\in N,
\]
the normal subgroup $\pi(N)$ of $\Out(F_g)$ contains the class of $\varepsilon_w\varepsilon_{w'}$. Moreover, $f$ maps the class of $w$ in $H_1(V_g;\Z/2)$ to the class of $w'$, which is a different element of a basis. Hence, $\pi(f)\in\pi(N)$ acts nontrivially on $H_1(F_g;\Z/2)$, and Lemma~\ref{lem:Out} gives $\SOut(F_g)\subseteq\pi(N)$.

\emph{Step 3.} Let $x\in\m{V_g}$ with $\pi(x)\in\pi(N)$. Then, $\pi(x)=\pi(n)$ for some $n\in N$, so $\overline{n}x\in\ker\pi=\mathcal{L}_g$, which is contained in $N$ by Step~1. Hence, $x\in N$, that is, $N=\pi^{-1}(\pi(N))$. By Step~2 and \eqref{eq:preimage},
\[
N\supseteq\pi^{-1}\bigl(\SOut(F_g)\bigr)=[\m{V_g},\m{V_g}].
\]
Since $[\m{V_g},\m{V_g}]$ has index two in $\m{V_g}$ and equals $\ker\delta$, the normal closure $N$ is $\m{V_g}$ if $\delta(f)=-1$. If $\delta(f)=1$, then $f\in\ker\delta$, so $N\subseteq[\m{V_g},\m{V_g}]$, and therefore $N=[\m{V_g},\m{V_g}]$. This completes the proof of Theorem~\ref{thm:C}.

\begin{remark}\label{rem:recover}
Theorem~\ref{thm:C} does not apply to $t_1$ and the handle $W_1$ directly. By \cite[Lemma~5.3]{IshidaSato}, the subsurface $t_1(S_1)$ carries the classes $x_2$ and $x_1+y_2$, and the algebraic intersection number of $x_1+y_2$ with $y_1$ is $\pm1$. Since two disjoint subsurfaces carry classes with zero intersection number, $t_1(S_1)$ cannot be disjoint from $S_1$. On the other hand, $k_1(\alpha_1)=\alpha_2$ and $k_1(\beta_1)=\beta_2$ by \cite[p.~211]{Wajnryb1998}, so $k_1(S_1)=S_2$ and $k_1(W_1)=W_2$. As $s_1$ preserves $W_1$, both $k_1$ and $k_1\overline{s_1}$ displace $W_1$. We have $\delta(k_1)=\delta(t_1)=-1$, since $\delta$ is trivial on meridional twists, and hence $\delta(k_1\overline{s_1})=1$. Thus Theorem~\ref{thm:C} shows that $k_1$ normally generates $\m{V_g}$ and that the normal closure of $k_1\overline{s_1}$ is $[\m{V_g},\m{V_g}]$. The proofs of Theorems~\ref{thm:normal} and~\ref{thm:comm} are independent of this section and do not use Lemma~\ref{lem:inversions}.
\end{remark}

\begin{remark}\label{rem:hyp}
Place $V_g$ in $\mathbb{R}^3$ with its handles in a row, and let $\iota$ be the rotation by $\pi$ about the horizontal axis meeting each handle twice. It restricts to the hyperelliptic involution of $\Sigma_g$, which acts as $-I$ on $H_1(\Sigma_g;\Z)$. Since $-I$ is central in $\mathrm{Sp}_{2g}(\Z)$, every conjugate of $\iota$ in $\m{V_g}$ acts as $-I$, and so the normal closure of $\iota$ acts on $H_1(\Sigma_g;\Z)$ through $\{\pm I\}$. In particular, it does not contain $A_1$, which lies in $[\m{V_g},\m{V_g}]$ by Lemma~\ref{lem:delta}. Hence, for every $g\geq 3$ the conclusion of Theorem~\ref{thm:C} fails for $\iota$, and so $\iota$ displaces no handle of $V_g$. For odd $g$ this happens although $\delta(\iota)=(-1)^g=-1$.
\end{remark}

\subsection{Elements of finite order}
We construct the elements in Theorem~\ref{thm:D} as symmetries of graphs in $\mathbb{R}^3$. Let $\Gamma\subset\mathbb{R}^3$ be a compact connected graph of rank $g$, made of straight segments and round circles, and suppose that $\Gamma$ is invariant under an orientation-preserving isometry $\tau$ of $\mathbb{R}^3$. A sufficiently small metric neighbourhood $N(\Gamma)$ of $\Gamma$ is then a handlebody: it is a union of small balls around the vertices and thin solid tubes along the edges, and its genus is the rank $g$ of $H_1(\Gamma;\Z)$. Moreover, $N(\Gamma)$ is $\tau$-invariant. Identifying $N(\Gamma)$ with $V_g$, the restriction of $\tau$ gives an element of $\m{V_g}$. A different identification changes this element only by conjugation, which affects neither its normal closure nor its determinant. Since $N(\Gamma)$ deformation retracts onto $\Gamma$, the determinant $\delta(\tau)$ is the determinant of the action of $\tau$ on $H_1(\Gamma;\Z)\cong H_1(V_g;\Z)$.

In the graphs below, a \emph{petal} is a circle $P$ meeting the rest of $\Gamma$ at a single vertex $p$, with exactly one incident half-edge at $p$ outside $P$. Write $\ell$ for the corresponding edge. A transverse disk across the tube about $\ell$, chosen near $p$, cuts off a solid torus $W_P$ containing $P$. If $P$ and $\tau(P)$ are disjoint, we can take the disk sufficiently close to $p$ and the invariant regular neighbourhood sufficiently thin that $W_P$ and $\tau(W_P)$ are disjoint.

\begin{corollary}\label{cor:rotation}
Let $g\geq 3$, and let $R\in\m{V_g}$ be the rotation of order $g$ described below. For $1\leq m\leq g-1$, the normal closure of $R^m$ in $\m{V_g}$ is $\m{V_g}$ if $m(g-1)$ is odd, and it is $[\m{V_g},\m{V_g}]$ if $m(g-1)$ is even.
\end{corollary}

\begin{proof}
Let $R$ be the rotation through $2\pi/g$ about the $z$-axis. Let $u_1,\ldots,u_g$ be the orbit of $(1,0,0)$, indexed cyclically by $R(u_i)=u_{i+1}$, and put $\ell_i=[0,u_i]$. For $r>0$ sufficiently small, the circles $P_i$ in the plane $z=0$ with radius $r$ and centres $(1+r)u_i$ are pairwise disjoint. Each meets the closed unit disk only at $u_i$, and $R(P_i)=P_{i+1}$. Their union with the segments $\ell_i$ is an $R$-invariant graph $\Gamma$ of rank $g$. Orient all the circles $P_i$ counterclockwise. Then, $R$ maps the class of $P_i$ to the class of $P_{i+1}$, indices taken modulo $g$. Hence, it permutes a basis of $H_1(\Gamma;\Z)$ cyclically; in particular $R^m$ acts nontrivially on homology for $1\leq m\leq g-1$, so $R$ has order $g$ in $\m{V_g}$. The matrix of $R^m$ is the permutation matrix of the $m$th power of a cycle of length $g$, whose sign is $(-1)^{m(g-1)}$. Therefore
\[
\delta(R^m)=(-1)^{m(g-1)}.
\]
For $1\leq m\leq g-1$ the petal $R^m(P_1)=P_{1+m}$ is disjoint from $P_1\cup \ell_1$, so $R^m$ displaces the handle $W_{P_1}$. The claim follows from Theorem~\ref{thm:C}.
\end{proof}

In particular, for even $g$ the rotation $R$ itself normally generates $\m{V_g}$, and for $g\equiv 2\pmod 4$ so does the involution $R^{g/2}$.

An involution of this kind already appears in Wajnryb's presentation, through the relations (P10)(e). Recall the element
\[
z=A_1A_2\cdots A_g\,s_1t_1t_2\cdots t_{g-1}\,s_1t_1\cdots t_{g-2}\cdots s_1t_1\,s_1\,C_{\{1,\ldots,g\}}
\]
of \cite[Definition~3]{Wajnryb1998}. By \cite[pp.~211--212]{Wajnryb1998}, after an isotopy the handlebody $V_g$ is symmetric with respect to a vertical axis (the $z$-axis in \cite[Figure~1]{Wajnryb1998}), and $z$ is the rotation by $\pi$ about this axis. It maps the $i$th handle onto the $(g+1-i)$th handle, and in particular it maps $\alpha_1$ and $\beta_1$ to $\alpha_g$ and $\beta_g$.

\begin{corollary}\label{cor:z}
Let $g\geq 3$. The normal closure of $z$ in $\m{V_g}$ is $\m{V_g}$ if $g\equiv 1,2\pmod 4$, and it is $[\m{V_g},\m{V_g}]$ if $g\equiv 0,3\pmod 4$.
\end{corollary}

\begin{proof}
Since $z$ maps $\alpha_1$ and $\beta_1$ to $\alpha_g$ and $\beta_g$, it maps $S_1$ to $S_g$ and $W_1$ to $W_g$, which is disjoint from $W_1$. By Lemma~\ref{lem:delta}, $\delta$ is trivial on Dehn twists about meridians and takes the value $-1$ on $s_1$ and on each $t_i$. Since $\delta$ is a homomorphism, $\delta(z)$ is $(-1)$ raised to the number of letters $s_1$ and $t_i$ in the word defining $z$. This word contains $g$ letters $s_1$ and $(g-1)+(g-2)+\cdots+1=g(g-1)/2$ letters $t_i$, and its remaining letters are twists about meridians. Hence,
\[
\delta(z)=(-1)^{g+g(g-1)/2}=(-1)^{g(g+1)/2}.
\]
The number $g(g+1)/2$ is odd precisely when $g\equiv 1,2\pmod 4$. The claim now follows from Theorem~\ref{thm:C}.
\end{proof}

The following construction gives a single family of graph models for all four residue classes of $g$ modulo four.

\begin{proposition}\label{prop:involution}
For every $g\geq 3$ there is an involution $\tau\in\m{V_g}$ which displaces a handle of $V_g$ and satisfies $\delta(\tau)=-1$.
\end{proposition}

\begin{proof}
Let $\tau(x,y,z)=(-x,-y,z)$ be the rotation by $\pi$ about the $z$-axis. The graph will consist of a small $\tau$-invariant core $B$, which we use to adjust the parity of the determinant, together with $k$ pairs of petals interchanged by $\tau$. Consider the following $\tau$-invariant graphs, each containing the points $(\pm1,0,0)$:
\begin{itemize}
\item[(a)] the circle $B_a=\{x^2+y^2=1,\ z=0\}$;
\item[(b)] the segment $B_b=[-1,1]\times\{0\}\times\{0\}$;
\item[(c)] the boundary $B_c$ of the rectangle $[-1,1]\times\{0\}\times[0,1]$;
\item[(d)] the union $B_d$ of the boundaries of the rectangles $[-1,1]\times\{0\}\times[0,1]$ and $[-1,1]\times\{0\}\times[1,2]$.
\end{itemize}
The restriction of $\tau$ to the plane $z=0$ is a rotation by $\pi$, which preserves the orientation of the circle $B_a$, so $\tau$ fixes the class of $B_a$. The restriction of $\tau$ to the plane $y=0$ is the reflection $(x,z)\mapsto(-x,z)$, which reverses the orientation of every circle in this plane that is symmetric about the $z$-axis. Hence, $\tau$ reverses the class of $B_c$ as well as the classes of the two rectangles in $B_d$. Therefore the determinant of $\tau$ on $H_1(B)$ is $1$ for $B=B_a,B_b,B_d$ and $-1$ for $B=B_c$, while the rank of $H_1(B)$ is $1$, $0$, $1$ and $2$, respectively.

Let $k\geq 1$. Let $A$ be the segment from $(-1,0,0)$ to $(-1-k,0,0)$, and for $1\leq j\leq k$ let $\ell_j$ be the segment from $(-1-j,0,0)$ to $(-1-j,0,\tfrac14)$ and $P_j$ the circle of radius $\tfrac14$ in the plane $y=0$ centred at $(-1-j,0,\tfrac12)$. Put
\[
\Gamma=B\cup A\cup\tau(A)\cup\bigcup_{j=1}^{k}\bigl(\ell_j\cup P_j\cup\tau(\ell_j)\cup\tau(P_j)\bigr).
\]
\begin{figure}[htbp]
\centering
\includegraphics[width=0.7\textwidth]{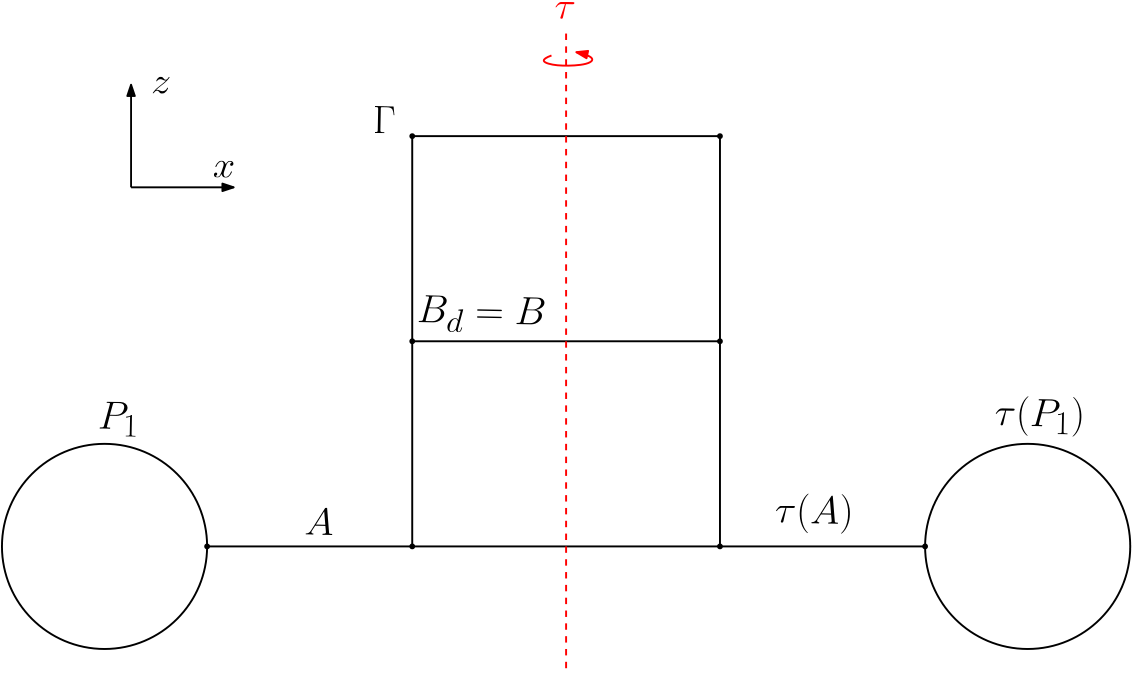}
\caption{The genus-four graph of Proposition~\ref{prop:involution}, shown schematically with the short petal stems suppressed. In the plane $y=0$, the half-turn $\tau$ acts by reflection across the $z$-axis.}
\label{fig:gamma}
\end{figure}

This is a connected $\tau$-invariant graph, and the circles $P_j$ and $\tau(P_j)$ are petals. The segments $A$, $\tau(A)$, $\ell_j$ and $\tau(\ell_j)$ form trees attached to $B$, so they do not contribute to homology. An example for the graph $\Gamma$ is depicted in Figure~\ref{fig:gamma}. Hence, $H_1(\Gamma;\Z)$ is the direct sum of $H_1(B;\Z)$ and the free abelian group on the classes of the $2k$ petals. If we orient $\tau(P_j)$ as the image of $P_j$, then $\tau$ interchanges the classes of $P_j$ and $\tau(P_j)$, since $\tau^2$ is the identity. The matrix of $\tau$ on the petal classes is therefore the permutation matrix of a product of $k$ disjoint transpositions, with determinant $(-1)^k$. Hence, $\Gamma$ has rank $\operatorname{rk}H_1(B)+2k$, and the determinant of $\tau$ on $H_1(\Gamma)$ is $(-1)^k$ times its determinant on $H_1(B)$. Choosing
\[
(B,k)=
\begin{cases}
\bigl(B_a,\tfrac{g-1}{2}\bigr) & \text{if } g\equiv 3\pmod 4,\\[2pt]
\bigl(B_d,\tfrac{g-2}{2}\bigr) & \text{if } g\equiv 0\pmod 4,\\[2pt]
\bigl(B_c,\tfrac{g-1}{2}\bigr) & \text{if } g\equiv 1\pmod 4,\\[2pt]
\bigl(B_b,\tfrac{g}{2}\bigr) & \text{if } g\equiv 2\pmod 4,
\end{cases}
\]
we obtain a graph of rank $g$ with $k\geq 1$, and in each case $\delta(\tau)=-1$. Indeed, $k$ is odd in the first, second and fourth cases, where the determinant on $H_1(B)$ is $1$, and $k$ is even in the third case, where it is $-1$. Finally, $P_1$ lies in the half-space $x<0$ and $\tau(P_1)$ in $x>0$, so the two petals are disjoint, and $\tau$ displaces the handle $W_{P_1}$.
\end{proof}

\begin{proof}[Proof of Theorem~\ref{thm:D}]
By Proposition~\ref{prop:involution} and Theorem~\ref{thm:C}, the involution $\tau$ normally generates $\m{V_g}$; it is nontrivial in $\m{V_g}$ because $\delta(\tau)=-1$. If $g$ is even, then $g-1$ is odd, and Corollary~\ref{cor:rotation} with $m=1$ shows that the rotation $R$ of order $g$ normally generates $\m{V_g}$.
\end{proof}

\section*{Tool Use}

The manuscript was prepared using \LaTeX, and the figures were created using Ipe. Generative AI tools were used only for language editing, grammatical checks, and
assistance with \LaTeX\ formatting. All mathematical results, proofs, and arguments were developed independently by the authors.

\end{document}